\documentclass[11pt]{article}
\usepackage{amsmath,amssymb,amsthm}

\IfFileExists{lmodern.sty}{%
  \usepackage[T1]{fontenc}
  \usepackage{lmodern}
}{%
  \DeclareTextSymbolDefault{\textasteriskcentered}{OMS}
}

\IfFileExists{geometry.sty}{%
  \usepackage[margin=1in]{geometry}
}{%
  \setlength{\textwidth}{\dimexpr\paperwidth-2in\relax}
  \setlength{\textheight}{\dimexpr\paperheight-2in\relax}
  \setlength{\oddsidemargin}{0pt}
  \setlength{\evensidemargin}{0pt}
  \setlength{\topmargin}{\dimexpr-\headheight-\headsep\relax}
}

\IfFileExists{hyperref.sty}{%
  \usepackage[colorlinks=true,linkcolor=blue,citecolor=blue,urlcolor=blue]{hyperref}
}{}
\providecommand{\href}[2]{#2}
\providecommand{\pdfbookmark}[3][]{}
\providecommand{\hypersetup}[1]{}

\hypersetup{
  pdftitle={MDS Conjecture in Characteristic at Least Five},
  pdfauthor={Bocong Chen, Jing Huang, and Guanghui Zhang},
  pdfsubject={The length of linear MDS codes over finite fields},
  pdfkeywords={linear MDS codes, arcs, finite geometry, incidence homology, divided powers}
}

\newtheorem{theorem}{Theorem}[section]
\newtheorem{lemma}[theorem]{Lemma}

\newcommand{\F}{\mathbb F}
\newcommand{\im}{\operatorname{im}}
\newcommand{\Sym}{\operatorname{Sym}}
\newcommand{\proofpart}[2]{%
  \par\medskip
  \pdfbookmark[2]{#1}{#2}%
  \noindent\textbf{#1.}\enspace\ignorespaces}

\DeclareRobustCommand{\ArticleEmails}{%
  \raggedright E-mail addresses: \textit{%
  \mbox{\href{mailto:mabcchen@scut.edu.cn}{mailto:mabcchen@scut.edu.cn} (B. ~Chen)},
  \mbox{\href{mailto:jhuangmath@foxmail.com}{jhuangmath@foxmail.com} (J.~Huang)},
  \mbox{\href{mailto:zghui@squ.edu.cn}{zghui@squ.edu.cn} (G.~Zhang)}.}}

\title{MDS Conjecture in Characteristic at Least Five}
\author{Bocong Chen$^1$, Jing Huang$^2$ and Guanghui Zhang$^3$%
  \thanks{\ArticleEmails}}
\date{\small
$1.$ School of Mathematics, South China University of Technology, Guangzhou 510641, China\\
  $2.$ School of Mathematics and Information Science, Guangzhou University, Guangzhou 510006, China\\
  $3.$ School of Mathematics and Physics, Suqian University, Suqian, Jiangsu 223800, China}

\begin{document}
\maketitle

\begin{abstract}
Let $q$ be a power of a prime $p\ge5$. We prove that the maximum
length of a linear maximum distance separable code of dimension
$2\le k\le q$ over $\F_q$ is $q+1$. 
\end{abstract}

{\small
\begin{quote}

\end{quote}}

\section{Introduction}\label{sec:intro}

Let $\F_q$ be the field of $q=p^f$ elements, where $p$ is prime
and $f\ge1$ is an integer. All underlying vector spaces are
finite-dimensional over the indicated field.
For $1\le k\le n$, a linear $[n,k]$ code is a $k$-dimensional
subspace of $\F_q^n$.
Its minimum Hamming distance $\delta$ satisfies the Singleton
bound $\delta\le n-k+1$~\cite{Singleton}. A code attaining equality is
called \emph{maximum distance separable} (MDS). Equivalently, any
$k$ coordinates of a codeword determine the entire word. Thus an
MDS code permits recovery from any $n-k$ erasures. For fixed
$q$ and $k$, how large can $n$ be?

In a generator matrix, the recovery condition says that every
$k$ columns are linearly independent. Over any field $F$, an \emph{arc of rank $k$} in a space of
dimension $k$ is an indexed family of $n\ge k$ vectors such
that every $k$ of them form a basis. For $F=\F_q$ and $k\ge2$,
the columns represent $n$ distinct points of $\mathrm{PG}(k-1,q)$,
no $k$ in a hyperplane. Thus, for $k\ge2$, the maximum
length of a linear MDS code over $\F_q$ is the maximum
size of an arc of the same rank over $\F_q$.

For $2\le k\le q$, the polynomial evaluation idea of
Reed and Solomon~\cite{ReedSolomon} gives the following extended
code. Evaluate a polynomial of degree at most $k-1$ at every
element of $\F_q$ and append its coefficient of $x^{k-1}$.
Any $k$ evaluations determine the polynomial, as do $k-1$
evaluations together with the appended coefficient. In the
monomial basis the $q+1$ columns represent a \emph{normal
rational curve}~\cite[Sections~3 and~5]{BLSurvey}. For $k=2$
these points exhaust the projective line. In higher dimensions,
proving that this particular arc cannot be extended would
still leave the question of the sizes of other arcs.

For odd $q$, Segre~\cite[pp.~359--360, 378]{SegreArcs}
asked for the maximum size of an arc and the structure of arcs
of that size. In the plane the maximum is $q+1$, and Segre
proved that every such extremal arc is a conic~\cite{SegreOvals}.
He also established the bound $q+1$ in projective dimensions
$r=3,4$ for $q\ge r+2$, and asked about the existence of
$(q+2)$-point arcs for $r\ge5$ and $q\ge r+2$.
Here the rank is $k=r+1$.

The \emph{MDS conjecture} predicts that for $2\le k\le q$
the maximum length is $q+1$, except when $q$ is even and
$k\in\{3,q-1\}$, in which case it is $q+2$~\cite{BLSurvey}.
For even $q\ge4$, the tangents to a nonsingular conic pass
through a common point. Adjoining this point gives an arc
of size $q+2$ and rank three, and the dual code has dimension
$q-1$. Chen and Huang~\cite[Theorem~1.1]{CH} report the
even-characteristic bound for nontrivial linear MDS codes
($2\le k\le n-2$). Their preprint also mentions an independent
report by Kumar~\cite[p.~3]{CH}.

\proofpart{From planar arcs to the middle dimensions}{intro-history}
Suppose now that $q$ is odd. It suffices to exclude arcs of size
$q+2$, since every larger arc contains one. At length $q+2$, both $k$ and $q+2-k$ are at least two.
Duality for linear MDS codes~\cite[p.~117]{Singleton}
allows us to exchange these dimensions and assume
$k\le(q+1)/2$.

For $k\ge4$, projection from the span of $k-3$ arc points
leaves a planar arc of size $q+5-k$. Indeed, any three
remaining points together with the center labels give a basis.
Projection arguments of Segre~\cite{SegreArcs} and Kaneta and
Maruta~\cite{KM} connect conic containment for large planar
arcs with bounds in higher dimensions. See the discussion
preceding Corollary~4 of~\cite{BLPlanar}. For fixed odd $p$
and $q=p^f$ with $f>1$, the resulting ranges have order
$\sqrt q$. For nonsquare $q$ the planar input is due to
Voloch~\cite{Voloch}, as summarized in~\cite[Section~15]{BLSurvey}.
For square $q$, Ball and Lavrauw~\cite[Corollary~4]{BLPlanar}
obtain the bound for $k\le\sqrt q-\sqrt q/p+2$. Near
$k=(q+1)/2$ the projection has only about $q/2$ points.

A second approach uses determinant relations. Ball~\cite{Ball}
proved the conjecture for $k\le p$, settling the prime-field
case by duality. Ball and De Beule~\cite[Theorem~5.2]{BDB}
obtained $k\le2p-2$ over proper extension fields.
Ball and Chowdhury developed a matrix formulation in work
presented separately in~\cite{BallArcs,Chowdhury}.
The conjectured presence of a vector with exactly one nonzero
entry in the column space of the relevant matrix would give
a range linear in $q$ for fixed odd $p$,
as explained after Conjecture~1 in~\cite{BallArcs}.

In a 2026 preprint, Fan~\cite[Theorem~1.1]{Fan} gives the bound
for the two ranges
\[
  k\le D(p,q)\quad\text{or}\quad k\ge q+2-D(p,q),
  \qquad
  D(p,q)=\left\lfloor\frac{(p-2)q+6p-10}{2p-3}\right\rfloor .
\]
To describe the argument, let $3\le k\le(q+1)/2$ and put
$e=q-2k+5$, so that $q+2=2k-3+e$. For a hypothetical arc
$(v_i)_{i\in X}$ of size $q+2$, consider the matrix
of~\cite[Definition~1.3]{Chowdhury} with parameter $e$.
Its rows are indexed by $(k-1)$-subsets $C$ of $X$.
Its columns are indexed by disjoint subsets $(U,A)$ of $X$
of sizes $e$ and $k-2$, respectively. Fix an order on $X$
and write $v_C$ for the columns on $C$ in the induced order.
In the convention of~\cite[Section~4.4]{Fan}, the matrix is
\[
  \mathcal M(C;(U,A))=
  \begin{cases}
    \displaystyle\prod_{i\in U}\det(v_i,v_C),
       & A\subseteq C\subseteq X\setminus U,\\
    0, & \text{otherwise}.
  \end{cases}
\]
The construction in~\cite[Section~12]{BLSurvey} yields a
left-kernel vector of $\mathcal M$ with every coordinate
nonzero, as explained in~\cite[Lemma~5.1]{Fan}.

For a parameter $0\le n'\le q$ and an arc of size $2k-3+n'$,
Chowdhury's full-row-rank conjecture~\cite[Conjecture~1.9]{Chowdhury}
assumes both $k\le p+n'(p-2)$ and $2k\le q+4-n'$.
The latter fails by one at $n'=e$.
Fan~\cite[Corollary~4.5 and Eq.~(5.1)]{Fan} removes the latter
restriction, giving full row rank for $\mathcal M$ when
\[
  k\le p+(p-2)e,\qquad\text{equivalently}\qquad k\le D(p,q).
\]
At $k=(q+1)/2$ one has $e=4$, so the right side of the
first inequality stays fixed as $q$ grows with $p$ fixed.

\proofpart{Main result}{intro-result}
The following bound holds throughout the conjectured range
of dimensions for $p\ge5$.

\begin{theorem}\label{thm:main}
Let $q$ be a power of a prime $p\ge5$ and let $2\le k\le q$.
The maximum length of a linear MDS code of dimension $k$ over
$\F_q$ is $q+1$. Equivalently, the maximum size of an arc of
rank $k$ over $\F_q$ is $q+1$.
\end{theorem}

In particular, the theorem covers
$D(p,q)<k<q+2-D(p,q)$ whenever this interval contains integers.
For example, $D(5,125)=56$, so the two ranges above leave
$57\le k\le70$. The maximum redundancy $n-k$ of a linear MDS code
at fixed $q$ and $k$ is $q+1-k$, attained by the extended Reed--Solomon code.

\proofpart{Raising the degree}{intro-method}
Our proof uses polarization to increase the degree from $e$ to
$e+s$ by adjoining $s$ auxiliary columns to the dual arc. Each
auxiliary coordinate occurs at most once in each monomial.
This allows us to recover the original relations by contraction.

Let $X$ and $S$ be disjoint finite sets of original and auxiliary
labels. For columns $(w_i)_{i\in X\cup S}$ in an $F$-space $W$,
where $\operatorname{char} F=p$, put
\[
  K_A=\ker\left(F^A\longrightarrow W,\quad e_i\longmapsto w_i\right)
  \qquad (A\subseteq X\cup S).
\]
Here $F^A$ has standard basis $(e_i)_{i\in A}$ and is embedded
by zero extension in $F^{X\cup S}$. For $m\ge0$ write
$\Gamma^m V=(\Sym^m(V^*))^*$ and let $v^{[m]}$ be evaluation
at $v$ on homogeneous polynomials of degree $m$.
Inclusions induce inclusions on divided powers by duality.
We use $\Gamma^0 V=\bigwedge^0 V=F$ and take negative
divided and exterior powers to be zero.

Let $G^m(A)$ be the span of the basis monomials in $\Gamma^m F^A$
with exponents at most one on $A\cap S$, a condition we call
\emph{multiaffinity} in the auxiliary labels. Put
\[
  L^m(A)=G^m(A)\cap\Gamma^m K_A,\qquad
  L^m_a=\bigoplus_{\substack{A\subseteq X\cup S\\|A|=a}}L^m(A).
\]
An empty direct sum is zero. The unsigned incidence map
$d:L^m_a\to L^m_{a+1}$ is given by
$(dP)(D)=\sum_{i\in D}P(D\setminus\{i\})$, using the natural
inclusions. Each extension by $p$ labels is counted $p!$ times,
so $d^p=0$. We call elements of $\ker d$ cycles and elements
of $\im d^{p-1}$ boundaries, in the terminology of modular
incidence homology~\cite{Fan,MnukhinSiemons}.

On the ambient divided-power algebra, $\iota_j$ lowers a positive
exponent at $j$ by one with coefficient one and kills monomials
missing $j$. Write $\iota_S=\prod_{j\in S}\iota_j$.
On arrays we apply contractions coefficientwise without changing
the indexing subset. An empty product of operators is the identity.

Suppose now that $q$ is odd and that $(v_i)_{i\in X}$ is an arc
of rank $k$ over $\F_q$ with
\[
  |X|=n=q+2,\qquad 4\le k\le(q+1)/2,\qquad
  \ell=n-k,\quad b=\ell+1,\quad e=\ell-k+3=q-2k+5 .
\]
Over any extension $F$ of $\F_q$, write
$\widehat c=(c(v_i))_{i\in X}$ for $c\in(F^k)^*$. Choose a
surjection $\pi:F^X\to W$ with kernel the space of all
$\widehat c$. The columns $w_i=\pi(e_i)$ form the \emph{Gale
dual}, an arc of rank $\ell$. For $I\subseteq X$ with $|I|=b$ put $C=X\setminus I$,
so $|C|=k-1$. Using the induced order on $C$, set
\[
  c_C=\det(v_C,\,\cdot\,),\qquad
  x_C=\prod_{i\in I}c_C(v_i)^{-2}.
\]
The vector $\widehat c_C$ vanishes on $C$ and is nonzero at
every label in $I$ by the arc property. Thus it is a nonzero
element of $K_I$, which has dimension $b-\ell=1$.
For an $e$-subset $U$ of $I$, the squarefree coordinate of
$(\widehat c_C)^{[e]}$ at $U$ is
$\prod_{i\in U}c_C(v_i)$. For every $(k-2)$-subset $A$ of $C$
this equals $\mathcal M(C;(U,A))$. Indeed, moving $v_i$ past
the $k-1$ columns of $C$ in each determinant contributes
$(-1)^{e(k-1)}=1$ since $e$ is even. This parity also makes
the divided power independent of the order of $C$.

\begin{theorem}\label{thm:polarized-boolean}
Under the preceding assumptions, let $S$ consist of $s$ new
labels, $0\le s<q$, and choose arbitrary columns $w_j\in W$
for $j\in S$. There exists $P_S\in L^{e+s}_{b+s}$ with $dP_S=0$
such that for every $b$-subset $I$ of $X$ and $C=X\setminus I$,
\begin{equation}\label{eq:polarized-initial}
  \iota_S P_S(I\cup S)=(-1)^s x_C(\widehat c_C)^{[e]} .
\end{equation}
\end{theorem}

For $S=\varnothing$ and any column index $(U,A)$ of
$\mathcal M$, the squarefree $U$-coordinate of
$(dP_\varnothing)(X\setminus A)=0$ is precisely
\[
  \sum_{\substack{C\supseteq A,\ |C|=k-1\\C\cap U=\varnothing}}
     x_C\prod_{i\in U}c_C(v_i)=0 .
\]
Thus $(x_C)_C$ is a left-kernel vector of $\mathcal M$.
The construction starts on a projected line and is motivated
by the formal differentiation in~\cite[Lemma~4.1]{CH}.
Extracting squarefree coefficients avoids division by $s!$.
We use both the original and auxiliary labels in an incidence
complex with a Koszul differential. For $s=k-2$ the degree is
$e+s=\ell+1$, where the following vanishing result applies.

\begin{theorem}\label{thm:multiaffine-primitive}
Let $F$ have characteristic $p\ge5$, and let $4\le k\le\ell-1$.
Suppose that $(w_i)_{i\in X\cup S}$ is an arc of rank $\ell$
over $F$, with $|X|=\ell+k$ and $|S|=s=k-2$. Put $m=\ell+1$
and $B=m+s$. Then
\[
  \ker\bigl(d:L^m_B\longrightarrow L^m_{B+1}\bigr)
  =\im\bigl(d^{p-1}:L^m_{B-p+1}\longrightarrow L^m_B\bigr).
\]
\end{theorem}

Over an infinite extension we can choose the auxiliary columns
so that the enlarged family is an arc. For $p\ge5$,
Theorem~\ref{thm:multiaffine-primitive}
then gives $P_S=d^{p-1}Y$ with $Y$ itself multiaffine in $S$.
Only terms indexed by sets containing $S$ can survive
contraction by $\iota_S$. Their contracted coefficients
are supported on at most $\ell$ original labels. Independence
then gives $\iota_S Y=0$ by the Koszul kernel description.
Contraction commutes with $d$, contradicting
\eqref{eq:polarized-initial}. The proof of the length bound
is independent of the rank theorem of~\cite{Fan} and the
even-characteristic bound of~\cite{CH}.

Section~\ref{sec:preliminary} develops the incidence and Koszul
calculations.
Sections~\ref{sec:polarization} and~\ref{sec:vanishing} prove
Theorems~\ref{thm:polarized-boolean}
and~\ref{thm:multiaffine-primitive}, respectively.
Section~\ref{sec:conclusion} completes the proof of
Theorem~\ref{thm:main}.

\section{Preliminaries}\label{sec:preliminary}

Throughout this section $F$ is a field of odd characteristic $p$.
In this and subsequent sections we write $I+i$ for $I\cup\{i\}$
and $I-i$ for $I\setminus\{i\}$. All spaces indexed by subsets
are zero outside the range of possible subset sizes.

\proofpart{Gale duality}{pre-duality}
Let $(v_i)_{i\in X}$ be an arc of rank $k$ in $F^k$, with
$|X|=n>k$ and $\ell=n-k$. The map $c\mapsto\widehat c$ is
injective because the columns span $F^k$. We may therefore take
$W$ to be the quotient of $F^X$ by its image and let
$w_i=\pi(e_i)$, where $\pi:F^X\to W$ is the quotient map.

\begin{lemma}\label{lem:dual}
The Gale dual $(w_i)_{i\in X}$ is an arc of rank $\ell$.
Under the coordinate pairing on $F^X$, the map $\pi^*$ identifies
$W^*$ with
\[
 \mathcal R_X=\ker\left(F^X\longrightarrow F^k,\quad
                     e_i\longmapsto v_i\right).
\]
\end{lemma}
\begin{proof}
If $|I|=\ell$ and $\widehat c$ is supported on $I$, then $c$
vanishes on the $k$ columns outside $I$. These form a basis,
so $c=0$. Thus $\pi$ maps $F^I$ isomorphically onto $W$.
The image of $\pi^*$ is the annihilator of $\ker\pi$, which is
$\mathcal R_X$ since $\sum_i a_i c(v_i)=c(\sum_i a_i v_i)$
for all $c$.
\end{proof}

\proofpart{Divided powers and the Koszul differential}{pre-koszul}
For any family $(w_i)$ in $W$, write
$W_A=\langle w_i:i\in A\rangle$ and let $K_A$ be its relation
space as in Section~\ref{sec:intro}. For $h\ge0$ the space $\Gamma^h V$ identifies with the
invariant tensors $(V^{\otimes h})^{\mathfrak S_h}$, where
$\mathfrak S_h$ permutes the factors. Indeed, $\Sym^h(V^*)$
is the quotient of $(V^*)^{\otimes h}$ by permutation
differences. Dualizing gives the invariants in every
characteristic. In the basis dual to the monomials of
$\Sym^h(V^*)$, the coordinates of $v^{[h]}$ are the monomials
in the coordinates of $v$, with no multinomial factors. In $\Gamma^h F^A$ we denote
the basis vector of exponent vector $\nu$ by
$e^{[\nu]}=\prod_{i\in A}e_i^{[\nu_i]}$.

Multiplication by $e_i$ in the divided-power algebra defines
an operator $\varepsilon_i$. It raises the exponent at $i$ by
one with coefficient $\nu_i+1$. The contraction $\iota_i$ lowers
that exponent with coefficient one when $\nu_i>0$. In particular,
$\iota_i z^{[h]}=z_i z^{[h-1]}$ for $h>0$ and
$z=(z_i)_{i\in A}\in F^A$. Define
\[
  \kappa:\Gamma^h F^A\longrightarrow W\otimes\Gamma^{h-1}F^A,
  \qquad f\longmapsto\sum_{i\in A}w_i\otimes\iota_i f .
\]
The coordinate formulas give
\begin{equation}\label{eq:polarized-commutator}
  \kappa\varepsilon_i f=\varepsilon_i\kappa f+w_i\otimes f .
\end{equation}
With an exterior factor, we use the convention
$\kappa(f\otimes\eta)=\sum_i\iota_i f\otimes(w_i\wedge\eta)$,
interchanging the tensor factors when convenient. The contractions
commute, so $\kappa^2=0$. The differential preserves the
restriction on auxiliary exponents defining $G^h(A)$.

\begin{lemma}\label{lem:koszul}
For a fixed total degree $m$, the cohomology in exterior degree
$v$ of the complex with terms
$\Gamma^{m-v}F^A\otimes\bigwedge^v W$ and differential $\kappa$
is naturally isomorphic to
\[
   \Gamma^{m-v}K_A\otimes\bigwedge^v(W/W_A).
\]
In particular, the kernel of $\kappa$ on $G^m(A)$ is $L^m(A)$.
\end{lemma}
\begin{proof}
Choose a complement to $K_A$ in $F^A$ and extend the images of a
basis of this complement to a basis of $W$. Each basis vector $u$
of the complement, with image $w$, contributes the isomorphisms
$u^{[a]}\mapsto u^{[a-1]}\otimes w$ for $a\ge1$. Only the
constant survives in this factor. The other factors have zero
differential and give the displayed space. The isomorphism sends
a divided power on $K_A$ tensored with an exterior class to the
class obtained by lifting its exterior factor to $W$. A change of lift is a sum of terms having a factor
$w\in W_A$. If $u\in F^A$ maps to $w$ and
$g\in\Gamma^{m-v}K_A$, then
$\kappa((ug)\otimes\eta)=g\otimes(w\wedge\eta)$
by~\eqref{eq:polarized-commutator} and $\kappa g=0$.
Thus the class is independent of the lift. In degree zero, intersecting the kernel
$\Gamma^m K_A$ with $G^m(A)$ gives the last assertion.
\end{proof}

\proofpart{Incidence maps}{pre-incidence}
Let $M=(M_I)$ be a family of vector spaces on the subsets of a
finite set. Assume that the maps for inclusions compose along
chains and that equality induces the identity. Put
$M_a=\bigoplus_{|I|=a}M_I$. For $u\ge0$ let
$E_u:M_a\to M_{a+u}$ sum the maps for all extensions by $u$
labels, so $E_0$ is the identity. Counting intermediate sets
gives
\[
  E_v E_u=\binom{u+v}{u}E_{u+v},\qquad
  d=E_1,\qquad d^t=t!E_t,\qquad d^p=0 .
\]
For $1\le t<p$ we write
\[
  H_a^t(M)=
  \frac{\ker(d^t:M_a\to M_{a+t})}
       {\im(d^{p-t}:M_{a-p+t}\to M_a)} .
\]
Here $d^t$ and $d^{p-t}$ can be replaced by $E_t$ and $E_{p-t}$,
respectively. For a finite filtration preserved by the incidence
maps, vanishing of $H_a^t$ on each graded piece implies vanishing
on $M$. Indeed, lift a preimage of the leading class of a cycle
and subtract its image under $E_{p-t}$. The resulting cycle lies
one step lower in the filtration.

Let $\mathcal B_h$ denote the Boolean system on $h$ labels, with
one basis vector for each subset and the unsigned incidence maps.
On tensor products put $E_u=\sum_{i=0}^u E_i\otimes E_{u-i}$,
so $\mathcal B_h=\mathcal B_1^{\otimes h}$. We denote by
$(\mathcal B_M)_{\le L}$ the quotient obtained by killing all
degrees above $L$.
For ordinary Boolean systems, complementation interchanges
the upward and downward incidence conventions. See
\cite[Section~3]{MnukhinSiemons} for the latter, and
\cite[Proposition~2.1(i)--(ii)]{Fan} for the untruncated cases
$t=1,p-1$ below.

\begin{lemma}\label{lem:boolean}
For $h\ge0$, $M\ge L\ge0$ and $1\le t<p$, we have
\begin{equation}\label{eq:truncated-vanish}
 H_a^t\bigl(\mathcal B_h\otimes(\mathcal B_M)_{\le L}\bigr)=0
 \qquad\text{if }2a+t\le h+L .
\end{equation}
In particular, $H_a^t(\mathcal B_h)=0$ if $2a+t\le h$.
\end{lemma}
\begin{proof}
Consider a divided-power string with basis $b_0,\ldots,b_v$
in degrees $c,\ldots,c+v$, on which
$E_u b_i=\binom{i+u}{u}b_{i+u}$. Out-of-range basis vectors
are zero. Call $c+v/2$ the center of this string. We first show
that $H_a^t$ vanishes if $2a+t\le2c+v$. Write $a=c+i$ with
$0\le i\le v$. Then $i+t\le v$, so the target of $E_t$ is
present. The coefficient $\binom{i+t}{t}$ vanishes in $F$
precisely when $i\bmod p\ge p-t$, by $(1+x)^p=1+x^p$.
In this case $i\ge p-t$ and $\binom{i}{p-t}\ne0$ in $F$.
Hence $b_i$ lies in the image of $E_{p-t}$.

Let $1,x$ be the basis of $\mathcal B_1$. In the tensor product
of the string with $\mathcal B_1$, the vectors
\[
  b_i\otimes 1+b_{i-1}\otimes x,\qquad 0\le i\le v+1,
\]
span a string of length $v+2$ by Pascal's identity. The quotient
is a string of length $v$ with basis the images of $b_i\otimes x$
for $0\le i<v$. This quotient is zero when $v=0$. Both nonempty
strings have center $c+(v+1)/2$.

Starting from $\mathcal B_0$, tensoring and refining the
filtration at each step gives a filtration of $\mathcal B_M$
by strings of center $M/2$. Truncation acts degree by degree
and is exact on graded spaces. A string with $2c+v=M$ survives
if $c\le L$, and its new center is
$(c+\min\{c+v,L\})/2\ge L/2$.
Tensoring over $F$ is exact, so the same refinement with
$h$ copies of $\mathcal B_1$ raises each center by $h/2$.
The vanishing for strings now gives~\eqref{eq:truncated-vanish}.
Taking $M=L=0$ proves the last assertion.
\end{proof}

\begin{lemma}\label{lem:quotient-vanish}
Let $(w_i)$ be an arc of rank $\ell$ on $n$ labels in $W$.
For $r\ge0$, put $Q_I=\bigwedge^r(W/W_I)$ with the natural
quotient maps. Then $H_a^t(Q)=0$ if $2a+t\le\ell-r$ and $1\le t<p$.
\end{lemma}
\begin{proof}
For $r=0$ this follows from Lemma~\ref{lem:boolean}, since
$n\ge\ell$. For $r>\ell$ the system is zero. Assume
$1\le r\le\ell$, choose $\ell$ columns as a basis and number
them $1,\ldots,\ell$. Write $[c]=\{1,\ldots,c\}$.
For $|I|\le\ell$, delete the basis labels in $I$ and then the
largest $|I\setminus[\ell]|$ remaining basis labels. The surviving
columns together with those on $I$ form a basis by the arc
property. Thus their images give a basis of $W/W_I$.

For $|I|>\ell$ the quotient is zero. For $|I|\le\ell$ write
$R(I)$ for the surviving basis indices, and let $w_D$ denote
the ordered wedge of the columns on $D$, here viewed modulo
$W_I$. Filter the wedge basis by increasing maximum $c=\max D$.
For $|I|<\ell$ and $j\notin I$, the set $R(I+j)$ is obtained
by deleting $j$ from $R(I)$ if $j\in R(I)$, and by deleting
$\max R(I)$ otherwise. The latter case includes a basis label
already discarded. In the first case wedges containing $j$ map
to zero. In the second case the lost vector is a combination of
the remaining vectors modulo $W_{I+j}$, so every wedge losing
that factor maps into strictly lower filtration. Other wedges
are unchanged. Thus different $D$ with the same maximum give
separate summands in the associated graded system.

For $D$ with $\max D=c$, survival requires $I\cap D=\varnothing$
and at least $|I\setminus[\ell]|$ unoccupied basis indices
larger than $c$. Equivalently,
\[
  I\cap D=\varnothing,\qquad |I\setminus[c]|\le\ell-c .
\]
The $c-r$ indices of $[c]\setminus D$ are unrestricted.
The corresponding graded summand is
\[
  \mathcal B_{c-r}\otimes(\mathcal B_{n-c})_{\le\ell-c}.
\]
By Lemma~\ref{lem:boolean} its cohomology vanishes when
$2a+t\le(c-r)+(\ell-c)=\ell-r$. Passing through the filtration
proves the result.
\end{proof}

\section{Construction of the polarized cycle}\label{sec:polarization}

We prove Theorem~\ref{thm:polarized-boolean}. Retain its notation
and recall that
\[
  b=\ell+1,\qquad e=2b-q-1=\ell-k+3,\qquad e\ge4 .
\]
Let $R=F[Z_i:i\in X]$ be the polynomial ring in the formal
heights and write $Z=(Z_i)_{i\in X}$. We extend the vector
spaces, the maps and the notation $\widehat c$ by scalars to
$R$. A divided power of a polynomial vector is defined by the
same monomial coordinates as over $F$. Before applying operators
that may enlarge support, we embed the coefficients on all
subsets of $X$ in $\Gamma^\bullet F^X\otimes_F R$.
We choose the covectors normalizing projected directions over
$\F_q$, even when the auxiliary columns are defined over $F$.

\proofpart{The initial array}{cycle-initial}
For a $b$-subset $I$ of $X$ put $C=X\setminus I$. Choose a
covector $D_C$ depending linearly on the heights on $C$ and
satisfying $D_C(v_i)=Z_i$ for $i\in C$. Such an interpolant
exists by the independence of these columns. For $0\le h\le s$
define
\begin{equation}\label{eq:height}
 M_h^0(I)=[t^h]\,
 \frac{(\widehat c_C+t(Z-\widehat D_C))^{[e+h]}}
      {\prod_{i\in I}(c_C(v_i)+t(Z_i-D_C(v_i)))^2}.
\end{equation}
Brackets denote coefficient extraction in the expansion at
$t=0$. We set $[t^a]=0$ on power series when $a<0$. Each denominator
factor has nonzero constant term. The vector in the numerator is
supported on $I$, and the coefficient is homogeneous of degree
$h$ in $Z$. In particular,
\[
  M_0^0(I)=x_C(\widehat c_C)^{[e]} .
\]

\begin{lemma}\label{lem:interpolation}
The array $M_h^0$ is independent of the interpolants $D_C$
and of the ordering of the columns used in $c_C$.
\end{lemma}
\begin{proof}
Put $t=1/u$ and consider
\[
 \frac{(u\widehat c_C+Z-\widehat D_C)^{[e+h]}}
 {\prod_{j\in I}(u c_C(v_j)+Z_j-D_C(v_j))^2}.
\]
This is $u^{e+h-2b}=u^{h-q-1}$ times the series in
\eqref{eq:height} evaluated at $1/u$. Hence its coefficient
of $u^{-q-1}$ is $M_h^0(I)$. Two interpolants differ by a
multiple of $c_C$, so changing $D_C$ translates $u$.
Under $u\mapsto u+a$ the term $u^{-q-1+j}$ contributes
$\binom{-q-1+j}{j}a^j=(-1)^j\binom qj a^j$ to the coefficient
of $u^{-q-1}$. This binomial identity holds over the integers.
Only $0\le j\le h$ can occur, and all terms with $1\le j\le h<q$
vanish in $F$ since $(1+x)^q=1+x^q$.
Finally, changing $c_C$ to $-c_C$ replaces $t$ by $-t$ and
multiplies the numerator by $(-1)^{e+h}$. The coefficient is
unchanged because $e$ is even.
\end{proof}

\proofpart{The first tensor slot}{cycle-first}
We extend $M_h^0$ to arrays $M_h^r$ with values in
$\Gamma^r W^*\otimes\Gamma^{e+h}F^I$ on subsets $I$ of size
$b+r$. For an array indexed by $h$, set $M_h=0$ for $h<0$
and introduce the commuting operators
\[
  (T_iM)_h=\partial_{Z_i} M_h-\varepsilon_i M_{h-1}.
\]
To pass from $r$ to $r+1$ we prescribe the values
\begin{equation}\label{eq:slot}
  M_h^{r+1}(J)(w_i,\ldots)=(T_i M^r)_h(J-i),
  \qquad |J|=b+r+1,\quad i\in J .
\end{equation}
In particular, $\varepsilon_i$ is applied after zero extension
from $J-i$ to $J$. The operators $T_i$ commute because the
partial derivatives, the shift in $h$ and multiplication by
the $e_i$ commute. For a symmetric multilinear form $M$ of
positive order, $\iota_{\pi Z}M$ denotes insertion of $\pi Z$
in one $W^*$ slot. The operators $\iota_j$ instead act on
the divided-power coordinates of the label space.

\begin{lemma}\label{lem:first}
For $r=0$, the prescription~\eqref{eq:slot} determines a unique
array $M_h^1$ and gives $dM_h^0=-\iota_{\pi Z}M_h^1$.
\end{lemma}
\begin{proof}
Fix $J$ of size $b+1$ and put $A=X\setminus J$, of size $k-2$.
The columns on $J$ project to distinct directions in the
two-dimensional quotient by the span of the columns on $A$.
Since $|J|=\ell+2=q+4-k\le q$, at least one of the $q+1$
directions over $\F_q$ is missing. Choose an $\F_q$-basis
$\alpha,\beta$ of the annihilator of the columns on $A$ with
$\alpha$ vanishing on a missing direction. Thus
$\alpha_i=\alpha(v_i)\ne0$ for $i\in J$. Fix a single ordering
of $A$ for all $i$. Choose $D_A$ linearly in $(Z_a)_{a\in A}$
with $D_A(v_a)=Z_a$ for $a\in A$. Write
\[
 H_i=Z_i-D_A(v_i),\quad
 r_i=\beta(v_i)/\alpha_i,\quad u_i=r_i+t H_i/\alpha_i .
\]
Taking partial fractions in $u$ coordinatewise gives
\begin{equation}\label{eq:partial}
 \frac{(\widehat\beta-u\widehat\alpha+t(Z-\widehat D_A))^{[e+h]}}
 {\prod_{i\in J}\alpha_i^2(u-u_i)^2}
 =\sum_{i\in J}\left(
 \frac{a_{h,i}(t)}{(u-u_i)^2}+\frac{b_{h,i}(t)}{u-u_i}\right).
\end{equation}
The coefficients are regular at $t=0$ because the $r_i$
are distinct. The numerator has $u$-degree at most $e+h$
and the denominator has degree $2(b+1)$, so the difference
is at most $h-q-3<0$. There is no polynomial part.

By Lemma~\ref{lem:interpolation} we may order $A$ first in
$A+i$ and take $D_{A+i}=D_A+(H_i/\alpha_i)\alpha$.
On the two-dimensional quotient the nonzero alternating form
$\det(v_A,\,\cdot\,,\,\cdot\,)$ is $c\,\alpha\wedge\beta$
for a common $c\in\F_q^*$. Consequently
$c_{A+i}=\lambda_i(\beta-r_i\alpha)$ with $\lambda_i=c\alpha_i$.
Let $R_{h,i}(u,t)$ be the left side of~\eqref{eq:partial}
after multiplication by $(u-u_i)^2$. Put
$Y_i(t)=\widehat\beta-r_i\widehat\alpha+t(Z-\widehat D_{A+i})$.
Evaluation gives
\[
 a_{h,i}(t)=R_{h,i}(u_i,t)=
 \alpha_i^{-2}\frac{Y_i(t)^{[e+h]}}
 {\prod_{j\in J-i}Y_i(t)_j^2}.
\]
The series in~\eqref{eq:height} for $J-i$ is therefore
$\lambda_i^{e+h-2b}\alpha_i^2 a_{h,i}(t/\lambda_i)$.
Since $\lambda_i\in\F_q^*$,
\[
 M_h^0(J-i)=\lambda_i^{-q-1}\alpha_i^2[t^h]a_{h,i}(t)
           =c^{-2}[t^h]a_{h,i}(t).
\]

By~\eqref{eq:partial},
$\partial_u R_{h,i}(u_i,t)=b_{h,i}(t)$, where the derivative
is taken before evaluation. At fixed $u$ the denominator of
$R_{h,i}$ is independent of $Z_i$. For $h\ge1$ differentiation
of the numerator acts as $t\varepsilon_i$ on the numerator
with $h$ replaced by $h-1$, by the monomial formula for
divided powers. Since $\partial_{Z_i}u_i=t/\alpha_i$, we obtain
\[
 \partial_{Z_i}a_{h,i}
     =t\varepsilon_i a_{h-1,i}+(t/\alpha_i)b_{h,i}.
\]
After taking coefficients the first term cancels the
multiplication term in $T_i$. For $h=0$ the constant term of
$a_{0,i}$ is independent of $Z$. Thus in all cases
\[
 (T_iM^0)_h(J-i)=c^{-2}\alpha_i^{-1}[t^{h-1}]b_{h,i}.
\]

The coefficients of $u^{-1}$ and $u^{-2}$ in~\eqref{eq:partial}
give
\[
  \sum_i b_{h,i}=0,\qquad \sum_i(a_{h,i}+u_i b_{h,i})=0 .
\]
The coefficient of $u^{-q-1}$ on the right is
\[
  \sum_i(q u_i^{q-1}a_{h,i}+u_i^q b_{h,i})
  =\sum_i u_i^q b_{h,i},
\]
since $q=0$ in $F$. On the left, expand
$(u-u_i)^{-2}=u^{-2}\sum_{d\ge0}(d+1)u_i^d u^{-d}$.
Each power of $t$ from a denominator costs at least one
additional power of $u^{-1}$, since $u_i$ is affine in $t$.
Each power of $t$ from the numerator lowers its maximal
$u$-degree by one. Thus for $v\ge0$ the largest possible
$u$-exponent in $[t^v]$ is $h-q-3-v$. For $v=h-1,h$
this is at most $-q-2$ whenever $v\ge0$. The negative
$t$-coefficient for $h=0$ is zero by convention. Since $r_i\in\F_q$ and $h<q$,
$u_i^q\equiv r_i\pmod {t^q}$. Thus
\[
 [t^{h-1}]\sum_i r_i b_{h,i}=[t^h]\sum_i r_i b_{h,i}=0 .
\]
Let $y_i=(T_iM^0)_h(J-i)$. We have shown that
$\sum_{i\in J}\alpha(v_i)y_i=\sum_{i\in J}\beta(v_i)y_i=0$.
The columns on $A$ form a basis of the common kernel of
$\alpha,\beta$. Thus in each coefficient coordinate there
are unique $y_a$ for $a\in A$ with
$\sum_{a\in A}v_a y_a=-\sum_{i\in J}v_i y_i$.
The completed tuple belongs coordinatewise to the relation
space in Lemma~\ref{lem:dual}. Via $\pi^*$ this defines a unique
$M_h^1(J)\in W^*\otimes_F\Gamma^{e+h} F^J\otimes_F R$
with the prescribed values. Finally,
\[
 (dM_h^0)(J)
 =-c^{-2}[t^h]\sum_i u_i b_{h,i}
 =-\sum_{i\in J} H_i (T_iM^0)_h(J-i)
 =-\iota_{\pi Z}M_h^1(J).
\]
The last step uses $\pi\widehat D_A=0$ and the interpolation on $A$.
\end{proof}

\proofpart{Higher tensor orders}{cycle-recursion}
Commutativity of the $T_i$ ensures symmetry at each step of
the construction. We use this to derive two recursions, one for
each differential.

\begin{lemma}\label{lem:recursion}
For $0\le h\le s$ and $0\le r\le\min(h,k-1)$,
\eqref{eq:height} and~\eqref{eq:slot} define arrays
\[
 M_h^r(I)\in\Gamma^r W^*\otimes\Gamma^{e+h}F^I,
 \qquad |I|=b+r,
\]
homogeneous of degree $h-r$ in $Z$. With the arrays taken to be
zero for $r>h$, $r>k-1$ or $h<0$, they satisfy
\begin{align}
 d M_h^r&=-\iota_{\pi Z}M_h^{r+1},
     \label{eq:polarized-recursion}\\
 \kappa M_h^r&=\pi Z\otimes M_{h-1}^r .
     \label{eq:polarized-koszul}
\end{align}
\end{lemma}
\begin{proof}
Lemma~\ref{lem:first} gives the first step of the construction.
For the step from $r$ to $r+1$ take $1\le r<k-1$ and
$|J|=b+r+1$. The prescribed table on $J^{r+1}$ is symmetric
in the last $r$ slots. For distinct first two labels $i,j$,
either ordering gives
$(T_i T_j M^{r-1})_h(J\setminus\{i,j\})$ in the remaining
slots. Equal labels require no comparison. Hence the entire
table is symmetric.

The map $W^*\to F^J$ given by evaluation is injective because
the columns on $J$ span $W$. Let $D$ be its image. In each
coefficient coordinate the table belongs to
$F^J\otimes D^{\otimes r}$ and, by symmetry, to the analogous
space for each choice of the exceptional slot. Their intersection
is $D^{\otimes(r+1)}$, as seen in a basis adapted to $D$.
This gives the unique symmetric tensor on $W$ without averaging.
Its divided-power support lies in $J$. From the degree $h$
in~\eqref{eq:height}, each successive slot reduces the height
degree by one, either by differentiation or by using $h-1$.
Thus the new degree is $h-r-1$, with zero output for $r+1>h$.

For the induction in~\eqref{eq:polarized-recursion}, take
$1\le r<k-1$, $|J|=b+r+1$ and $i\in J$. Separate the
summand deleting $i$ and apply~\eqref{eq:slot} to every
other summand. This gives
\begin{align*}
 (dM_h^r)(J)(w_i,\ldots)
 &= (T_i d M^{r-1})_h(J-i)(\ldots)+M_h^r(J-i)(w_i,\ldots)\\
 &= -(T_i\iota_{\pi Z} M^r)_h(J-i)(\ldots)+M_h^r(J-i)(w_i,\ldots)\\
 &=-\iota_{\pi Z}(T_i M^r)_h(J-i)(\ldots).
\end{align*}
The derivative of $\pi Z$ is $w_i$, exactly accounting for the
cancellation. The $w_i$ on $J$ span $W$.
At the top subset size the incidence map has zero target.

For~\eqref{eq:polarized-koszul} we place the $W$ factor first.
At $r=0$ the identity follows by taking coefficients in
\eqref{eq:height}, since
$\pi(\widehat c_C+t(Z-\widehat D_C))=t\pi Z$.
If it holds at $r$, then~\eqref{eq:polarized-commutator} gives
\begin{align*}
 \kappa(T_i M^r)_h
 &=\partial_{Z_i}(\pi Z\otimes M_{h-1}^r)
   -\varepsilon_i(\pi Z\otimes M_{h-2}^r)-w_i\otimes M_{h-1}^r\\
 &=\pi Z\otimes(T_i M^r)_{h-1}.
\end{align*}
By~\eqref{eq:slot} the identity at order $r+1$ therefore
holds on all first-slot values $w_i$ for $i\in J$, which
span $W$. At orders above $h$ both sides vanish. For $h=0$
the initial coefficient on the right is interpreted as zero.
\end{proof}

\proofpart{Polarization without factorials}{cycle-polarization}
Fix a lift $z_j\in F^X$ of $w_j$ under $\pi$ for each $j\in S$.
For $H\subseteq S$, $h=|H|$ and $A\subseteq H$, $r=|A|$, set
\[
 N_{H,A}=
 \left[\prod_{j\in H\setminus A}t_j\right]
 M_h^r\left((w_i)_{i\in A}\,;\,
              Z=\sum_{j\in H\setminus A}t_j z_j\right).
\]
The first argument lists the $r$ symmetric slots.
These arrays have subset degree $b+|A|$ on $X$.
If $|A|>k-1$ the corresponding array is zero.
Lemma~\ref{lem:recursion} gives
\[
 dN_{H,A}=-\sum_{j\in H\setminus A}N_{H,A+j},
 \qquad
 \kappa N_{H,A}=\sum_{j\in H\setminus A}
                  w_j\otimes N_{H-j,A}.
\]
Indeed in either expression the linear factor $\pi Z$ supplies
one variable $t_j$ and the other variables occur in the remaining
tensor. We extract a squarefree coefficient, so the argument
also applies when $p$ divides $s!$.

Use the commutative algebra $F[\xi_j:j\in S]/(\xi_j^2:j\in S)$
and put $\xi_D=\prod_{j\in D}\xi_j$. The coefficient at
$I\subseteq X$ multiplied by $\xi_D$ is indexed by $I\cup D$.
Write $d_X$ for incidence on $X$ alone. On arrays involving
only the auxiliary labels in $H$, incidence on $X\cup H$ is
\[
 d_H^{\rm ext}=d_X+\sum_{j\in H}\xi_j ,
\]
where $\xi_j$ acts by multiplication. Thus $d_S^{\rm ext}$ is
the $d$ of Theorem~\ref{thm:polarized-boolean}. Set
\[
 N_H=\sum_{A\subseteq H}\xi_{H\setminus A}N_{H,A}.
\]
Its subset degree is $b+h$ and its divided-power entries are
supported on $X$. The two recurrences give
\begin{equation}\label{eq:polarized-sum}
 d_H^{\rm ext}N_H=0,\qquad
 \kappa N_H=\sum_{j\in H}\xi_j w_j\otimes N_{H-j}.
\end{equation}
In the first equality the term of $d_X N_{H,A}$ indexed by
$j\in H\setminus A$ cancels the term from multiplying
$\xi_{H\setminus(A+j)}N_{H,A+j}$ by $\xi_j$.

\begin{proof}[Proof of Theorem~\ref{thm:polarized-boolean}]
Extend divided powers to the full label space and put
$\varepsilon_D=\prod_{j\in D}\varepsilon_j$. Define
\[
 P_S=\sum_{D\subseteq S}(-1)^{|D|}\xi_D\varepsilon_D
       N_{S\setminus D}.
\]
Every term has subset degree $b+s$, divided-power degree $e+s$
and support in its indexing subset. The incidence operators
on subset indices commute with multiplication on the ambient
divided powers. Thus each term is killed by $d_S^{\rm ext}$
by~\eqref{eq:polarized-sum} and $\xi_j\xi_D=0$ for $j\in D$.

For $j\in S\setminus D$ the part from $\kappa N_{S\setminus D}$
indexed by $j$ is
\[
 (-1)^{|D|}\xi_{D+j} w_j\otimes
             \varepsilon_D N_{S\setminus(D+j)} .
\]
By~\eqref{eq:polarized-commutator} the commutator with
$\varepsilon_j$ in the term indexed by $D+j$ contributes
its negative. This pairs all terms, so $\kappa P_S=0$.
Every auxiliary exponent is at most one. By
Lemma~\ref{lem:koszul}, $P_S\in L^{e+s}_{b+s}$.

Contraction by $\iota_S$ kills every term except $D=S$.
Since $N_\varnothing$ has no auxiliary exponents, we obtain
\[
 \iota_S P_S(I\cup S)=(-1)^s N_\varnothing(I)
                     =(-1)^s M_0^0(I).
\]
This proves~\eqref{eq:polarized-initial}.
\end{proof}

\section{Vanishing with multiaffine coefficients}\label{sec:vanishing}

We now work under the assumptions of
Theorem~\ref{thm:multiaffine-primitive}. The argument uses only
the enlarged arc and the distinguished set $S$. In particular,
the original columns need not be defined over a finite field.
Recall that
\[
  s=k-2\le\ell-3,\qquad m=\ell+1,\qquad
  B=m+s,\qquad N=|X\cup S|=\ell+2s+2 .
\]
We will prove $H_B^1(L^m)=0$ by computing the cohomology of a
double complex in two orders.

\proofpart{The double complex}{vanishing-complex}
For $u,j\in\mathbb Z$ set
\[
  b_{2u}=B+pu,\qquad b_{2u+1}=B+1+pu,\qquad
  t_j=b_{j+1}-b_j .
\]
The steps $t_j$ alternate between $1$ and $p-1$, and
\begin{equation}\label{eq:steps}
  2b_j+t_j=2B+1+pj,\qquad 2B+1-N=m .
\end{equation}
Define a bounded double complex by
\[
  C^{j,v}=\bigoplus_{|A|=b_j}
       G^{m-v}(A)\otimes\bigwedge^v W,\qquad 0\le v\le\ell,
\]
taking the terms to be zero for $b_j\notin[0,N]$ or
$v\notin[0,\ell]$. The horizontal maps are $d^{t_j}$ and
the vertical maps are $(-1)^j\kappa$. Consecutive horizontal
maps compose to $d^p=0$. The Koszul differential squares to
zero and commutes with inclusions, so the signs make the two
differentials anticommute. Use total degree $j+v$ and the sum of these two differentials.
Since the double complex is bounded, the filtrations by rows
and by columns are finite in each total degree. Both spectral
sequences therefore converge to the cohomology of
$\operatorname{Tot} C$.

\begin{lemma}\label{lem:total}
We have $H^0(\operatorname{Tot} C)=0$.
\end{lemma}
\begin{proof}
Take horizontal cohomology first. A divided-power monomial with
support $T$ of size $z$ occurs on precisely the subsets containing
$T$. In column $j$ its horizontal cohomology factor is therefore
$H_{b_j-z}^{t_j}(\mathcal B_{N-z})$. On the diagonal $j+v=0$,
Lemma~\ref{lem:boolean} and~\eqref{eq:steps} imply that this
factor is zero unless
\begin{equation}\label{eq:diagonal}
  z<2b_j+t_j-N=m-pv\le m-v .
\end{equation}

Now fix $j$ and filter the entire induced vertical complex on
the horizontal cohomology page by increasing support size.
This is a filtration by subcomplexes since $\kappa$ cannot
enlarge support. The horizontal splitting by monomials is
a direct sum. A contraction preserving $T$ therefore induces
the identity between copies of the same Boolean cohomology
factor, while contractions decreasing the support disappear
on the associated graded.

Subtracting one from every positive exponent leaves only
variables in $T\cap X$, because the auxiliary exponents were
at most one. Consequently the graded complex for $T$ in
exterior degree $v$ is
\[
  H_{b_j-z}^{t_j}(\mathcal B_{N-z})\otimes
  \Gamma^{m-v-z} F^{T\cap X}\otimes\bigwedge^v W ,
\]
with differential $(-1)^j\kappa$ on the last two factors.
Indeed a lowering survives exactly when the residual exponent
at that label is positive.

At $j+v=0$ either the first factor vanishes or
\eqref{eq:diagonal} gives $m-v-z>0$ and $z\le m-1=\ell$.
In the latter case the columns on $T\cap X$ are independent.
By Lemma~\ref{lem:koszul} with total degree $m-z$, the graded
complex has zero cohomology there. The finite support
filtration gives the same conclusion for the column. Hence
the whole diagonal of total degree zero vanishes on the
second page, proving the assertion by convergence.
\end{proof}

\proofpart{Vertical cohomology}{vanishing-vertical}
For a fixed subset $A$, denote the cohomology in exterior degree
$v$ of $G^{m-\bullet}(A)\otimes\bigwedge^\bullet W$ by $V^v(A)$.
In the spectral sequence taking vertical cohomology first,
write
\[
  E_1^{j,v}=\bigoplus_{|A|=b_j}V^v(A),\qquad
  E_2^{j,v}=H_{b_j}^{t_j}(V^v).
\]
Here $t_{j-1}=p-t_j$, which gives exactly the stated
denominator on the second page. By Lemma~\ref{lem:koszul},
$V^0(A)=L^m(A)$. Thus the desired assertion is
$E_2^{0,0}=H_B^1(L^m)=0$. With the decreasing filtration
by columns, the differential on page $r\ge2$ has bidegree
$(r,1-r)$. Nothing leaves $(0,0)$ since the target has
negative exterior degree. An incoming differential on page
$r=v+1$ must start at $(-v-1,v)$ with $1\le v\le\ell$.

Fix such a $v$ and put
\[
  a=b_{-v-1},\qquad t=t_{-v-1},\qquad \Delta=B-a .
\]
We need only consider $a\ge0$. Going backwards from $B$, the
successive steps have sizes $p-1,1,p-1,1,\ldots$. Since $p\ge5$,
each pair has sum at least five, and an unpaired step has size
at least four. Hence
\begin{equation}\label{eq:backwards}
  \Delta\ge2(v+1),\qquad 2a+t=2B+1-p(v+1).
\end{equation}
For each $A$ write $I=A\cap X$ and $J=A\cap S$.

\begin{lemma}\label{lem:large}
If $a\ge\ell$, then $E_1^{-v-1,v}=0$.
\end{lemma}
\begin{proof}
Fix $A$ of size $a$. Choose a subset $D\subseteq A$ of
$\ell$ labels, taking as many original labels as possible.
The columns on $D$ form a basis of $W$. Filter the complex at
$A$ by increasing total exponent on $A\setminus D$.
The differential on the associated graded lowers only
exponents in $D$. For each fixed monomial on $A\setminus D$
of degree $c$, this leaves the complex on $D$ of total degree
$m-c$.

In basis coordinates the latter complex splits into tensor
factors with the usual exterior signs. For an original basis
label $i$, the maps
$e_i^{[d]}\mapsto e_i^{[d-1]}\otimes w_i$ for $d\ge1$
leave only the constant in cohomology. For an auxiliary basis
label $i$, only exponents zero and one are allowed. The map
$e_i\mapsto 1\otimes w_i$ leaves the two classes $1$ and
$e_i\otimes w_i$. Since $D$ spans $W$, there are no other
exterior directions. Over the field $F$, cohomology of this
tensor product is the tensor product of the factor cohomologies,
as is also seen by splitting off the two-term isomorphisms.
Thus any surviving class in exterior degree $v$ requires
$v$ auxiliary basis labels and $m-c=2v$.

If $|I|\ge\ell$, the basis has no auxiliary label and $v>0$
is impossible. Otherwise $I\subseteq D$ and all $a-\ell$
labels outside $D$ are auxiliary, so $c\le a-\ell$.
On the other hand, using $a=m+s-\Delta$ and~\eqref{eq:backwards},
\[
 (m-2v)-(a-\ell)=\ell-s+\Delta-2v
               \ge \ell-s+2\ge5 .
\]
Thus $c=m-2v$ is impossible as well. Every graded piece has
zero cohomology in degree $v$, so the finite filtration gives
$V^v(A)=0$.
\end{proof}

\begin{lemma}\label{lem:independent}
For $|A|\le\ell$, we have $V^v(A)=0$ if $2v<m$. If $2v\ge m$,
then
\begin{equation}\label{eq:independent}
 V^v(A)\cong
 \bigoplus_{\substack{T\subseteq A\cap S\\|T|=m-v}}
     \bigwedge^{2v-m}(W/W_A).
\end{equation}
For inclusions between subsets of size at most $\ell$, the maps
preserve the index $T$ and act by exterior quotient maps.
\end{lemma}
\begin{proof}
The columns on $A$ are independent. Extend them to a basis of
$W$. Each original label contributes cohomology only in
divided-power and exterior degrees both zero. For $i\in J$ the
exponent is at most one, so the surviving classes in its factor
are represented by $1$ and $e_i\otimes w_i$. The remaining
exterior directions are unrestricted. To obtain divided-power
degree $m-v$, we must choose the second class at $m-v$ auxiliary
labels. This uses $m-v$ exterior factors and leaves $2v-m$,
giving~\eqref{eq:independent}.

Fix a total order on $X\cup S$ and write $w_T$ for the wedge
of the columns on $T$ in that order, with $w_\varnothing=1$.
Put $g_T=\prod_{i\in T}e_i$. A representative in the
$T$-summand is $g_T\otimes(w_T\wedge y)$, where $y$ lifts
the exterior class. A change of lift is a sum of wedges
having a factor $w_i$ with $i\in A$. For $i\in T$ the resulting
term vanishes. For $i\in A\setminus T$ we have
\[
 \kappa\bigl((e_i g_T)\otimes(w_T\wedge\eta)\bigr)
    =g_T\otimes(w_i\wedge w_T\wedge\eta),
\]
since all other contributions repeat a wedge factor.
The product $e_i g_T$ is allowed even for an auxiliary $i$.
Up to the sign from ordering the wedge, this gives the
required boundary. The same representative maps to the
representative of the exterior quotient class on any larger
independent subset. This proves naturality, including when
that class maps to zero.
\end{proof}

\pagebreak[2]
\begin{lemma}\label{lem:small}
If $0\le a<\ell$, then $E_2^{-v-1,v}=0$.
\end{lemma}
\begin{proof}
By Lemma~\ref{lem:independent}, we may suppose that $2v\ge m$
and $a'=a-(m-v)\ge0$. We first claim that
\begin{equation}\label{eq:small-range}
  2a'+t\le\ell-v .
\end{equation}
Indeed, by~\eqref{eq:backwards} and $B=m+s$,
\[
 \begin{aligned}
  2a'+t-(\ell-v)
   &=2B+1-p(v+1)-2(m-v)-\ell+v\\
   &=2s+1-p-\ell-(p-3)v .
 \end{aligned}
\]
Since $s\le\ell-3$, the first four terms on the last line
sum to at most $\ell-5-p$, whereas
$(p-3)v\ge2v\ge\ell+1$. This proves~\eqref{eq:small-range}. In particular,
\[
  a+t=a'+t+(m-v)\le\ell-v+(m-v)\le\ell .
\]
Thus all three subset degrees $a-p+t$, $a$ and $a+t$ used to
compute the horizontal cohomology are covered by
Lemma~\ref{lem:independent}, with negative degrees interpreted
as zero.

Fix an index $T\subseteq S$ of size $m-v$ in~\eqref{eq:independent}.
Delete $T$ and project the other columns to $W/W_T$. They form
an arc of rank $\ell-(m-v)$, since adjoining $T$ to any
$\ell-(m-v)$ of their labels gives a basis of $W$. For a subset $A$ containing $T$, the quotient of $W/W_T$
by the projected span on $A\setminus T$ is canonically
$W/W_A$. Inclusions preserve $T$ by
Lemma~\ref{lem:independent}, so no other summand maps into
the $T$-summand. Deleting $T$ shifts the three relevant
subset degrees to $a'-p+t,a',a'+t$ and leaves the incidence
maps unchanged. The resulting cohomology is that of
Lemma~\ref{lem:quotient-vanish} at degree $a'$ on the
projected arc, of rank $\ell-(m-v)=v-1$.
As
\[
  \bigl(\ell-(m-v)\bigr)-(2v-m)=\ell-v ,
\]
Lemma~\ref{lem:quotient-vanish} and~\eqref{eq:small-range}
give zero for every $T$.
\end{proof}

\begin{proof}[Proof of Theorem~\ref{thm:multiaffine-primitive}]
Lemmas~\ref{lem:large} and~\ref{lem:small} show that every
possible source of a higher differential into $(0,0)$ vanishes
by the second page. Therefore
\[
  H_B^1(L^m)=E_2^{0,0}=E_\infty^{0,0}.
\]
The last group is a graded piece of $H^0(\operatorname{Tot} C)$,
which vanishes by Lemma~\ref{lem:total}.
\end{proof}

\section{The length bound for linear MDS codes}\label{sec:conclusion}

We first record the effect of contraction on a boundary. This is
the point at which the restriction on the auxiliary exponents of
a preimage is used.

\begin{lemma}\label{lem:contraction}
Under the hypotheses of Theorem~\ref{thm:multiaffine-primitive},
let $Y\in L^m_{B-p+1}$. Then $\iota_S d^{p-1}Y=0$.
\end{lemma}
\begin{proof}
View each coefficient as a divided power on the full label set
by extending it by zero in the other coordinates. The contractions
then commute with the inclusion maps, so it suffices to show
$\iota_S Y=0$. A summand indexed by a set missing a label of $S$
has zero contraction. This covers all summands if $B-p+1<s$.

Otherwise, consider a set $I\cup S$ with $I\subseteq X$ and
$|I|=B-p+1-s=\ell+2-p\le\ell$. Every auxiliary exponent in
$Y(I\cup S)$ is at most one. Hence $\iota_S Y(I\cup S)$ is
supported on $I$ alone. Since the contractions commute with
$\kappa$, Lemma~\ref{lem:koszul} gives
\[
  \iota_S Y(I\cup S)\in\Gamma^{m-s}K_I .
\]
The columns on $I$ are independent and $m-s=\ell-k+3>0$.
Thus the last space is zero.
\end{proof}

\pagebreak[2]
\begin{proof}[Proof of Theorem~\ref{thm:main}]
For the lower bound, take the $q+1$ columns
\[
 (1,t,t^2,\ldots,t^{k-1})^{\mathsf T}\quad(t\in\F_q),
 \qquad (0,\ldots,0,1)^{\mathsf T}.
\]
Any $k$ of them are independent by the Vandermonde determinant,
expanding along the last column when it occurs.

For the upper bound, suppose that an arc has at least $q+2$
columns and restrict it to $n=q+2$ of them. By
Lemma~\ref{lem:dual} we may replace the arc by its Gale dual
and assume $2\le k\le(q+1)/2$. Rank two is impossible since a projective line has only $q+1$
points. In rank three the other $q+1$ arc points determine
distinct lines through each arc point, exhausting all lines
through it. Hence every line meets the arc in zero or two
points. There is an external point since $q^2+q+1>q+2$.
The lines through it partition the arc into pairs, contrary
to the odd cardinality $q+2$. Thus $4\le k\le(q+1)/2$.
Let $(v_i)_{i\in X}$ be this arc and $(w_i)_{i\in X}$ its Gale
dual of rank $\ell=q+2-k\ge k+1$.

Extend scalars to an infinite extension $F$ of $\F_q$, for
instance its algebraic closure. Keep the notation $W,\pi$
for the extended space and map. Scalar extension preserves
the defining kernel and all nonzero minors. Choose
$s=k-2\le(q-3)/2<q$ auxiliary columns so that the enlarged
family remains an arc of rank $\ell$. At each step avoid the
spans of all $(\ell-1)$-subsets of the existing columns.
This is possible because the product of defining linear forms
of these hyperplanes is a nonzero polynomial and $F$ is infinite.
The original $v_i$ are still defined over $\F_q$, as required
by Theorem~\ref{thm:polarized-boolean}. With $b=\ell+1$ and
$e=\ell-k+3$, we have
\[
  e+s=\ell+1=m,\qquad b+s=m+s=B .
\]
Thus $P_S$ is a cycle in $L^m_B$.
Theorem~\ref{thm:multiaffine-primitive} gives
$P_S=d^{p-1}Y$ for some $Y\in L^m_{B-p+1}$.
By Lemma~\ref{lem:contraction}, $\iota_S P_S=0$.

On the other hand, choose any $b$-subset $I$ of $X$ and put
$C=X\setminus I$. For each $i\in I$, the coefficient of
$e_i^{[e]}$ in $\iota_S P_S(I\cup S)$ is, by
\eqref{eq:polarized-initial},
\[
  (-1)^s x_C\,c_C(v_i)^e\ne0 .
\]
This contradiction excludes arcs of size $q+2$ and proves the
upper bound.
\end{proof}

The construction in Section~\ref{sec:polarization} also works
in characteristic three, but the estimates in the vanishing
proof need not hold there. For example, for $p=3$, $q=27$,
$k=14$ and $v=8$, one gets $\ell=15$, $s=12$, $m=16$,
$B=28$, $a=b_{-9}=14$, $t=2$ and $a'=6$. Thus
$2a'+t=14>7=\ell-v$ in~\eqref{eq:small-range}.
This calculation concerns the scope of the argument only.
 
\pdfbookmark[1]{References}{references}

\end{document}